\documentclass[12pt]{amsart}
\usepackage{amsmath}
\usepackage{amsfonts}
\usepackage{amssymb}
\usepackage{amscd}
\usepackage{mathtools}
\usepackage{amsxtra}
\usepackage{amsthm}
\usepackage{graphicx}
\usepackage[dvipsnames]{xcolor}
\usepackage{booktabs}
\usepackage{multirow}
\newtagform{tiny}{\tiny(}{)}
\usepackage{threeparttable}
\usepackage{soul,xcolor}
\setstcolor{red}

\usepackage{hyperref}
\usepackage[abbrev,alphabetic]{amsrefs}
\usepackage[margin=1.25in]{geometry}
\usepackage{mathrsfs}

\usepackage{comment}
\usepackage{tikz-cd}
\usetikzlibrary{cd}

\tikzcdset{
  cells={font=\everymath\expandafter{\the\everymath\displaystyle}},
}

\usepackage{cleveref}

\makeatletter
\def\@tocline#1#2#3#4#5#6#7{\relax
  \ifnum #1>\c@tocdepth 
  \else
    \par \addpenalty\@secpenalty\addvspace{#2}%
    \begingroup \hyphenpenalty\@M
    \@ifempty{#4}{%
      \@tempdima\csname r@tocindent\number#1\endcsname\relax
    }{%
      \@tempdima#4\relax
    }%
    \parindent\z@ \leftskip#3\relax \advance\leftskip\@tempdima\relax
    \rightskip\@pnumwidth plus4em \parfillskip-\@pnumwidth
    #5\leavevmode\hskip-\@tempdima
      \ifcase #1
       \or\or \hskip 1em \or \hskip 2em \else \hskip 3em \fi%
      #6\nobreak\relax
    \hfill\hbox to\@pnumwidth{\@tocpagenum{#7}}\par
    \nobreak
    \endgroup
  \fi}
\makeatother

\newcommand{\rdown}[1]{\lfloor #1 \rfloor}

\newcommand{\cH}{\mathcal{H}}

\newcommand{\sO}{\mathcal{O}}

\newcommand{\m}{\mathfrak{m}}

\newcommand{\red}{\mathrm{red}}

\def\log{\operatorname{log}}

\def\Exc{\operatorname{Exc}}

\DeclareMathOperator{\Supp}{Supp}
\DeclareMathOperator{\Spec}{Spec}

\DeclareMathOperator{\codim}{codim}

\newcommand{\Sing}{\mathrm{Sing}}

\theoremstyle{plain}
\newtheorem{theorem}{Theorem}[section]

\newtheorem{corollary}[theorem]{Corollary}

\newtheorem*{claim*}{Claim}

\theoremstyle{definition}
\newtheorem{definition}[theorem]{Definition}

\newtheorem*{setup*}{Setup}

\theoremstyle{remark}
\newtheorem{remark}[theorem]{Remark}

\numberwithin{equation}{section}

\crefname{theorem}{Theorem}{Theorems}
\crefname{proposition}{Proposition}{Propositions}
\crefname{lemma}{Lemma}{Lemmas}
\crefname{corollary}{Corollary}{Corollaries}
\crefname{conjecture}{Conjecture}{Conjectures}
\crefname{claim}{Claim}{Claims}
\crefname{notation}{Notation}{Notations}
\crefname{remark}{Remark}{Remarks}
\crefname{example}{Example}{Examples}
\crefname{definition}{Definition}{Definitions}
\crefname{theoremA}{Theorem}{Theorems}

\title{Endomorphisms and higher Du Bois singularities}
\author{Tatsuro Kawakami}
\address{Graduate School of Mathematical Sciences, University of Tokyo, 3-8-1 Komaba,
Meguro-ku, Tokyo 153-8914, Japan}
\email{tatsurokawakami0@gmail.com}

\author{Jakub Witaszek} 
\address{Northwestern University, Department of Mathematics, Lunt Hall, 2033 Sheridan Road, Evanston, IL 60208, USA}
\email{jakub.witaszek@northwestern.edu}

\author{Shou Yoshikawa}
\address{Institute of Science Tokyo, Tokyo 152-8551, Japan}
\email{yoshikawa.s.9fe9@m.isct.ac.jp}


\begin{document}

\begin{abstract}
We prove that a normal isolated complex singularity admitting a finite contracting endomorphism is pre-$m$-Du Bois for every $m\geq 0$. 
\end{abstract}

\maketitle

\section{Introduction}

The Du Bois complex $\underline{\Omega}_X^\bullet$
generalizes the algebraic de Rham complex to singular
complex varieties.
Its shifted graded pieces
\[
    \underline{\Omega}_X^i
    := \operatorname{Gr}_F^i
    \underline{\Omega}_X^\bullet[i]
\]
provide derived analogues of the sheaves of differential
$i$-forms, recovering $\Omega_X^i$ when $X$ is smooth.
Following Shen, Venkatesh, and Vo \cite{SVV}, a reduced complex variety $X$
is said to have \emph{pre-$m$-Du Bois singularities} if
\[
    \cH^j(\underline{\Omega}_X^i)=0
    \qquad\text{for every }j>0
    \text{ and }0\leq i\leq m.
\]
For a normal variety, the case $m=0$ is equivalent
to the usual Du Bois property.
The pre-$m$-Du Bois condition isolates the vanishing
condition in the definition of higher Du Bois
singularities and is particularly well suited to
vanishing arguments.

The existence of finite endomorphisms, under suitable additional
assumptions, imposes strong restrictions on the singularities
of algebraic varieties.
This phenomenon has been studied in both commutative algebra
and birational geometry; see, for example,
\cite{AIM06,BdFF12,BH14,Yos22nonQGor}.
In particular, Boucksom, de Fernex, and Favre \cite{BdFF12}
proved that isolated $\mathbb{Q}$-Gorenstein singularities
admitting non-invertible finite endomorphisms are log canonical,
while Broustet and H\"oring \cite{BH14}
established log canonicity for normal $\mathbb{Q}$-Gorenstein
projective varieties admitting non-invertible polarized
endomorphisms.
The third author \cite{Yos22nonQGor} subsequently extended these results
to the non-$\mathbb{Q}$-Gorenstein setting by establishing
valuative log canonicity.
Since log canonical singularities are Du Bois,
in the $\mathbb{Q}$-Gorenstein setting these results establish
a connection between the existence of endomorphisms
and the zeroth piece of the Du Bois complex.

More recently, Totaro and the first author established
Bott vanishing for normal projective varieties admitting
int-amplified endomorphisms.
On the other hand, Shen, Venkatesh, and Vo
\cite[Corollary 7.6]{SVV} showed that, for a smooth projective
variety satisfying Bott vanishing, the affine cone associated
with any ample line bundle has pre-$m$-Du Bois singularities
for every $m\geq 0$.

Taken together, these results naturally lead to the question
of whether the existence of suitable endomorphisms imposes
restrictions not only on the zeroth piece but also on the
higher-degree pieces of the Du Bois complex.
In this paper, we give an affirmative answer to this question
in the case of isolated singularities admitting contracting
endomorphisms.

\begin{theorem}[\Cref{pre-m-Du-Bois-contracting}]
\label{pre-k-Du-Bois-contracting-intro}
Let $(R,\m)$ be a normal local ring essentially of finite type
over $\mathbb C$ with regular punctured spectrum.
If $R$ admits a finite contracting $\mathbb C$-algebra
endomorphism, then $R$ has pre-$m$-Du Bois singularities
for every $m\geq 0$.
\end{theorem}

Recall that a local endomorphism
$\varphi\colon(R,\m)\longrightarrow(R,\m)$
is \emph{contracting} if
$\varphi^e(\m)\subseteq\m^2$ for some integer $e>0$.

The above theorem is a special case of a more general
result, which we now describe.
Let $X$ be a normal affine scheme essentially of finite type
over $\mathbb C$,
let $Z\subseteq X$ be a closed subscheme such that
$\codim_X Z\geq 2$ and $X\setminus Z$ is regular,
and let $f\colon X\longrightarrow X$ be a finite
surjective endomorphism.
Suppose that some iterate $g=f^{e_0}$ satisfies
\[
    g^{-1}(Z_{\red})=Z_{\red}
    \quad\text{set-theoretically}
\qquad\text{and}\qquad
\operatorname{im}
    \bigl(g^*\mathcal I_Z\longrightarrow\sO_X\bigr)
    \subseteq\mathcal I_Z^2.
\]
Then, for every integer $m\geq 0$, if $Z_{\red}$
has pre-$m$-Du Bois singularities, so does $X$;
see \Cref{thm:pre-k-Du-Bois-contracting}.
The local version of this result yields
\Cref{pre-k-Du-Bois-contracting-intro}.

\section{Preliminaries}

\subsection{Notation and conventions}

Throughout the paper, we work over the field $\mathbb C$ of complex numbers.
A \emph{variety} is an integral separated scheme of finite type over
$\mathbb C$. We will also use the Du Bois complex for reduced separated
schemes of finite type over $\mathbb C$, which need not be irreducible.

For a complex $K$, we denote its
$i$-th cohomology sheaf by $\cH^i(K)$. If $Z\subseteq X$ is a closed
subscheme, then $X\setminus Z$ denotes the complement of its underlying
closed set, and $Z_{\red}$ denotes the associated reduced closed subscheme.

Let $X$ be a normal scheme essentially of finite type over
$\mathbb C$, and let $Z\subseteq X$ be a closed subscheme.
A \emph{log resolution of $(X,Z)$} is a projective birational
morphism $\pi\colon Y\longrightarrow X$ such that $Y$ is regular,
\[
    \mathcal I_Z\sO_Y=\sO_Y(-D)
\]
for some effective Cartier divisor $D$, and
$\Exc(\pi)\cup\Supp(D)$ is the support of a simple normal
crossings divisor.

For a $\mathbb Q$-divisor $D$ on a regular scheme $Y$
essentially of finite type over $\mathbb C$, we use the convention
\[
    \sO_Y(D):=\sO_Y\bigl(\rdown{D}\bigr).
\]
If $\mathcal E$ is a locally free sheaf on $Y$, we set
$\mathcal E(D):=\mathcal E\otimes\sO_Y(D)$.

\subsection{The Du Bois complex and higher Du Bois singularities}

Let $X$ be a reduced scheme essentially of finite type over
$\mathbb C$. We denote its filtered Du Bois complex by
$\bigl(\underline{\Omega}_X^\bullet,F\bigr)$
and set
\[
    \underline{\Omega}_X^i
    :=\operatorname{Gr}_F^i\underline{\Omega}_X^\bullet[i]
    \in D^b_{\mathrm{coh}}(X).
\]
Here and throughout, Du Bois complexes of schemes essentially
of finite type over $\mathbb C$ are defined locally by
localization from schemes of finite type over $\mathbb C$.
By the compatibility of differential forms with localization
and flat base change, the hyperresolution description and
the basic properties recalled below remain valid in this
setting.

If $\epsilon_\bullet\colon X_\bullet\longrightarrow X$
is a hyperresolution, then there is a canonical quasi-isomorphism
\[
    \underline{\Omega}_X^i
    \simeq R\epsilon_{\bullet,*}\Omega_{X_\bullet}^i.
\]
We refer to \cite[Chapter~5]{GNPP} and
\cite[Chapter~7.3]{Peter-Steenbrink(Book)} for the construction
and basic properties of the Du Bois complex.
If $X$ is regular, then
$\underline{\Omega}_X^i\simeq\Omega_X^i[0]$.

We set
\[
    \Omega_{X,h}^i:=\cH^0\bigl(\underline{\Omega}_X^i\bigr).
\]
This agrees with the sheaf of $h$-differentials; see \cite[\S~2.1]{SVV}.
Since $\underline{\Omega}_X^i$ has no negative cohomology sheaves, there is a
natural truncation morphism
\[
    \Omega_{X,h}^i[0]\longrightarrow\underline{\Omega}_X^i.
\]

\begin{definition}[\textup{\cite[Definition~1.1]{SVV}}]
Let $X$ be a reduced scheme essentially of finite type over $\mathbb C$, and let $m\geq0$. We say that $X$ has \emph{pre-$m$-Du Bois singularities}, or simply
that $X$ is \emph{pre-$m$-Du Bois}, if
\[
    \cH^j\bigl(\underline{\Omega}_X^i\bigr)=0
\]
for every $j>0$ and every $0\leq i\leq m$.
\end{definition}

Equivalently, $X$ is pre-$m$-Du Bois if and only if the natural morphism
\[
    \Omega_{X,h}^i[0]\longrightarrow\underline{\Omega}_X^i
\]
is a quasi-isomorphism for every $0\leq i\leq m$.

\begin{remark}
If $X$ is normal, then $\Omega_{X,h}^0\cong\mathcal O_X$.
If $R$ is a reduced ring essentially of finite type over
$\mathbb C$, we say that $R$ is \emph{pre-$k$-Du Bois} if $\Spec R$ is pre-$k$-Du
Bois.
\end{remark}

We will use the following standard exact triangle. Suppose that $X$ is normal,
$Z\subseteq X$ contains $\Sing(X)$, and
$\pi\colon Y\to X$ is a log resolution of $(X,Z)$ which is an isomorphism
over $X\setminus Z$. Set $E:=(\pi^{-1}(Z))_{\red}$. Then, for every $i\geq0$,
there is an exact triangle
\begin{equation}\label{eq:Du-Bois-pair-triangle}
    R\pi_*\Omega_Y^i(\log E)(-E)
    \longrightarrow \underline{\Omega}_X^i
    \longrightarrow \underline{\Omega}_{Z_{\red}}^i
    \xrightarrow{+1}.
\end{equation}

\subsection{Endomorphisms}

\begin{definition}
The following terminology will be used throughout the paper.
\begin{enumerate}
    \item Let $(R,\m)$ be a local ring and let
    $\varphi\colon(R,\m)\to(R,\m)$ be a local endomorphism. We say that
    $\varphi$ is \emph{contracting} if, for every integer $N>0$, there exists
    an integer $e>0$ such that
    \[
        \varphi^e(\m)R\subseteq\m^N.
    \]

    \item Let $f\colon X\to X$ be an endomorphism and let $Z\subseteq X$ be a
    closed subscheme with ideal sheaf $\mathcal I_Z$. For $e>0$, set
    \[
        \mathcal I_{Z,e}
        :=\operatorname{im}\bigl((f^e)^*\mathcal I_Z
        \longrightarrow\mathcal O_X\bigr).
    \]
    We say that $f$ is \emph{contracting along $Z$} if, for every integer
    $N>0$, there exists an integer $e>0$ such that
    $\mathcal I_{Z,e}\subseteq\mathcal I_Z^N$. We say that $Z_{\red}$ is
    \emph{totally invariant} under $f$ if
    \[
        f^{-1}(Z_{\red})=Z_{\red}
    \]
    set-theoretically.

    \item Let $X$ be a projective variety and let $f\colon X\to X$ be a
    surjective endomorphism. Following \cite{Men20}, we say that $f$ is
    \emph{int-amplified} if there exists an ample Cartier divisor $L$ on $X$
    such that $f^*L-L$ is ample.
\end{enumerate}
\end{definition}

For the contraction conditions above, it is enough to verify the inclusion
with exponent two. More precisely, if
$\varphi^{e_0}(\m)R\subseteq\m^2,$ 
then
\[
    \varphi^{re_0}(\m)R\subseteq\m^{2^r}
    \qquad\text{for every }r\geq1.
\]
Likewise, if $\mathcal I_{Z,e_0}\subseteq\mathcal I_Z^2$, then
\[
    \mathcal I_{Z,re_0}\subseteq\mathcal I_Z^{2^r}
    \qquad\text{for every }r\geq1.
\]

\section{Proof of the main theorem.}

In this section, we prove Theorem \ref{pre-k-Du-Bois-contracting-intro}.

\begin{theorem}\label{thm:pre-k-Du-Bois-contracting}
Let $m\geq 0$, let $X$ be a normal affine scheme essentially of finite type
over $\mathbb C$, and let $Z\subseteq X$ be a closed subscheme such that
\[
    \operatorname{codim}_X Z_{\red}\geq 2
    \qquad\text{and}\qquad
    X\setminus Z_{\red} \text{ is regular}.
\]
Let $f\colon X\to X$ be a finite surjective endomorphism. Suppose that there
exists an integer $e_0>0$ such that, for $g:=f^{e_0}$,
\begin{equation}\label{eq:invariance-and-contraction}
    g^{-1}(Z_{\red})=Z_{\red}
    \quad\text{set-theoretically}
    \quad \text{ and } \quad 
    \operatorname{im}\bigl(g^*\mathcal I_Z\to\mathcal O_X\bigr)
    \subseteq\mathcal I_Z^2.
\end{equation}
Assume that $Z_{\red}$ is pre-$m$-Du Bois. Then $X$ is pre-$m$-Du Bois.
\end{theorem}

\begin{proof}
Replacing $f$ by $g$, we may assume that \eqref{eq:invariance-and-contraction}
holds with $g=f$. By iterating, we have
\begin{equation}\label{eq:iterated-contraction}
    \operatorname{im}\bigl((f^r)^*\mathcal I_Z\to\mathcal O_X\bigr)
    \subseteq\mathcal I_Z^{2^r} \quad
    \text{ for }\  r\geq1.
\end{equation}

Choose a log resolution $\pi\colon Y\to X$ of $(X,Z)$ which is an isomorphism over $X\setminus Z$. Write
\[
    \mathcal I_Z\mathcal O_Y=\mathcal O_Y(-D),
    \qquad
    E:=(\pi^{-1}(Z))_{\red}.
\]
Thus $D$ is an effective Cartier divisor with $\Supp(D)=E$. 
\[
\begin{tikzcd}[column sep = large]
    \mathllap{ E= D_{\rm red} =  }\, (\pi^{-1}Z)_{\mathrm{red}}
        \arrow[r, hook] \arrow[d, "\pi|_E"']
    & Y \arrow[d, "\pi"] \\
    Z \arrow[r, hook]
    & X
\end{tikzcd}
\]
We may choose an
effective exceptional $\mathbb Q$-divisor $F$ such that
\[
    \Supp(F)=E,\qquad -F\text{ is $\pi$-ample},
    \qquad 0<\operatorname{coeff}_{E_i}(F)\leq1
\]
for every irreducible component $E_i$ of $E$. In particular,
$\mathcal O_Y(-F)=\mathcal O_Y(-E)$ under our convention.

Fix $0\leq i\leq m$. 
We can choose a sufficiently large and divisible positive integer
$t$ such that $tF$ is Cartier, $tF\geq E$, and
\begin{equation}\label{eq:relative-Serre}
    R^j\pi_*
    \bigl(\Omega_Y^i(\log E)\otimes\mathcal O_Y(-tF)\bigr)=0
    \quad \text{ for }\ j>0 \ \text{ and }\  0\leq i\leq m.
\end{equation}
by relative Serre vanishing, since $-F$ is $\pi$-ample.

Since $X$ is affine, we can choose a sufficiently divisible integer $ \ell>0$ such that $\ell F$ is Cartier and
$\mathcal O_Y(-\ell F)$ is generated by global sections. 
Set
\[
    \mathcal J:=\pi_*\mathcal O_Y(-\ell F)\subseteq\mathcal O_X.
\]
Since $F$ is effective with support $E$ and $\pi$ is an isomorphism away from
$Z$, one has $V(\mathcal J)=|Z|$. 
Hence
$\sqrt{\mathcal J}=\sqrt{\mathcal I_Z}$, and there is an integer $a>0$ such
that
\begin{equation}\label{eq:J-power}
    \mathcal J^a\subseteq\mathcal I_Z.
\end{equation}
Choose $r\gg0$ so that the  following coefficientwise inequality holds:
\begin{equation}\label{eq:choice-of-r}
    \frac{2^r}{a\ell}D\geq tF.
\end{equation}

Next, we resolve the indeterminacy locus of the rational lift of $f^r$ to $Y$. 
\[
\begin{tikzcd}[row sep=2.4em, column sep=3em]
    & Y_r \arrow[dl, "\sigma_r"'] \arrow[dr, "h_r"] & \\
    Y \arrow[rr, dashed, "\pi^{-1}\circ f^r\circ\pi"]
      \arrow[d, "\pi"']
    & & Y \arrow[d, "\pi"] \\
    X \arrow[rr, "f^r"'] & & X
\end{tikzcd}
\]
Namely, we choose a regular scheme $Y_r$ essentially of finite type over
$\mathbb C$ and morphisms
\[
    \sigma_r,h_r\colon Y_r\longrightarrow Y
\]
such that $\sigma_r$ is projective and birational, is an isomorphism over
$Y\setminus E$, and
\begin{equation}\label{eq:resolved-lift}
    \pi\circ h_r=f^r\circ\pi\circ\sigma_r.
\end{equation}
After further blow-ups, we may assume that
\[
    E_r:=(\sigma_r^{-1}E)_{\red}
\]
is a simple normal crossings divisor. By \eqref{eq:invariance-and-contraction}, we have $(h_r^{-1}E)_{\red}=E_r$.

We now choose an effective divisor in the relative linear system $|{-}\ell F|$. Since
$\mathcal O_Y(-{\ell}F)$ is globally generated over the affine scheme $X$, a
finite-dimensional subspace of its global sections generates it. By avoiding
the generic points of the finitely many subvarieties in question, we may
choose $s\in\Gamma(X,\mathcal J)$ such that the effective divisor
\[
    B:=\operatorname{div}_Y(s)-\ell F
\]
contains no component of $E$ and does not contain $h_r(C)$ for any
irreducible component $C$ of $E_r$. Put
\[
    H_Y:=\frac{1}{\ell}B
    \quad \text{ and } \quad 
    H:=\pi_*H_Y=\frac{1}{ \ell}\operatorname{div}_X(s).
\]
Then $H_Y$ is effective, $H_Y\sim_{\mathbb Q}-F$, and
\begin{equation}\label{eq:pullback-H}
    \pi^*H=H_Y+F.
\end{equation}
Moreover, $s\in\mathcal J\subseteq\sqrt{\mathcal I_Z}$, so
$|Z|\subseteq\Supp(H)$. Since $B$ has no exceptional component, it is the
strict transform of $\operatorname{div}_X(s)$. Consequently,
\begin{equation}\label{eq:image-of-HY}
    \pi(\Supp(H_Y))=\Supp(H)\supseteq|Z|.
\end{equation}

By \eqref{eq:J-power}, we have $s^a\in\mathcal I_Z$. Combining this with
\eqref{eq:iterated-contraction} shows that
\[
    (f^r)^*(s^a)\in\mathcal I_Z^{2^r}.
\]
Pulling back to $Y$ and using
$\mathcal I_Z\mathcal O_Y=\mathcal O_Y(-D)$, we obtain
\begin{equation}\label{eq:exceptional-growth}
    \pi^*(f^r)^*H-\pi_*^{-1}(f^r)^*H
    \geq \frac{2^r}{a\ell}D
    \geq tF.
\end{equation}
By the  generality of $s$, the divisor $h_r^*H_Y$ has no component contained
in $E_r$. Comparing divisors on the complement of $E_r$ therefore gives
\begin{equation} \label{eq:newidentity}
    h_r^*H_Y
    =\sigma_{r,*}^{-1}\bigl(\pi_*^{-1}(f^r)^*H\bigr).
\end{equation}
Thus, we obtain
\begin{align*}
 h_r^*H_Y+h_r^*F
 &\overset{(\ref{eq:pullback-H})}{=}h_r^*\pi^*H
  \overset{(\ref{eq:resolved-lift})}{=}\sigma_r^*\pi^*(f^r)^*H\\
 &\overset{(\ref{eq:exceptional-growth})}{\geq}
 \sigma_r^*\bigl(\pi_*^{-1}(f^r)^*H\bigr)+\sigma_r^*(tF)\\
 &\overset{(\ref{eq:newidentity})}{\geq} h_r^*H_Y+\sigma_r^*(tF),
\end{align*}
and therefore
\begin{equation}\label{eq:key-divisor-inequality}
    h_r^*F\geq\sigma_r^*(tF).
\end{equation}

By the Functoriality of the Du Bois complex, we have morphisms
\[
    \alpha_{r,i}\colon
    R\pi_*\Omega_Y^i(\log E)(-E)\longrightarrow(f^r)_* R\pi_*\Omega_Y^i(\log E)(-E).
\]
We claim that $\alpha_{r,i}$ is zero on each positive cohomology. To
see this, 
we consider a factorization
$\alpha_{r,i}$ as follows:
\begin{align*}
R\pi_*\Omega_Y^i(\log E)(-E)
&\overset{{E\, \geq\, F}}{\longrightarrow}
{R(\pi\circ h_r)_*
 \bigl(\Omega_{Y_r}^i(\log E_r)(-h_r^*F)\bigr)}\\
&\overset{(\ref{eq:resolved-lift})}{\longrightarrow}
(f^r)_*R(\pi\circ\sigma_r)_*
 \bigl(\Omega_{Y_r}^i(\log E_r)(-h_r^*F)\bigr)\\
&\overset{\eqref{eq:key-divisor-inequality}}{\longrightarrow}
(f^r)_*R(\pi\circ\sigma_r)_*
 \bigl(\Omega_{Y_r}^i(\log E_r)(-\sigma_r^*tF)\bigr)\\
&\ \ \,\overset{ \mathllap{\text{\cite[Thm~31.1(i)]{Mustata-Popa}}}\!\!\!\!\!\!}{\cong}
(f^r)_*R\pi_*
 \bigl(\Omega_Y^i(\log E)(-tF)\bigr)\\
&\overset{ tF\geq E}{\longrightarrow}
(f^r)_*R\pi_*
 \bigl(\Omega_Y^i(\log E)(-E)\bigr).
\end{align*}
By \eqref{eq:relative-Serre}, the { fourth} term in this factorization is a sheaf
concentrated in cohomological degree zero. It follows that
\begin{equation}\label{eq:nilpotence-on-A}
    \cH^j(\alpha_{r,i})=0
    \quad \text{ for }\ j>0 \text{ and } 0\leq i\leq m.
\end{equation}

For each $i$, taking the filtered colimit along
the pullback maps of $f$ in the triangle
\eqref{eq:Du-Bois-pair-triangle} and using the
exactness of filtered colimits, we obtain
\[
 \varinjlim_{j}(f^j)_*R\pi_*\Omega_Y^i(\log E)(-E)
 \longrightarrow
 \varinjlim_{j}(f^j)_*\underline{\Omega}_X^i
 \longrightarrow
 \varinjlim_{j}(f^j)_*\underline{\Omega}_{Z_{\red}}^i
 \xrightarrow{+1}.
\]
By \eqref{eq:nilpotence-on-A}, every local section of each
positive cohomology of the first term vanishes after $r$ further
transitions. Hence
\[
    \cH^j\left(\varinjlim_j(f^j)_*R\pi_*\Omega_Y^i(\log E)(-E)\right)=0
    \quad \text{ for }\ j>0.
\]
Since $Z_{\red}$ is pre-$m$-Du Bois, the third term has no positive
cohomologies for $0\leq i\leq m$. The long exact sequence of cohomology 
therefore gives
\begin{equation}\label{eq:colimit-DB-vanishing}
    \cH^j\left(
      \varinjlim_j(f^j)_*\underline{\Omega}_X^i
    \right)=0
    \quad \text{ for }\ j>0\ \text{ and }\  0\leq i\leq m.
\end{equation}

Finally, by \cite[Corollary~1.3]{Kim25}, the natural morphism
\[
    \underline{\Omega}_X^i\longrightarrow
    (f^n)_*\underline{\Omega}_X^i
\]
is split injective for every $n\geq1$. Thus the natural morphism from each
$\cH^j(\underline{\Omega}_X^i)$ to the colimit in
\eqref{eq:colimit-DB-vanishing} is injective.
Therefore, we conclude that
\[
    \cH^j(\underline{\Omega}_X^i)=0
    \quad \text{ for }\ j>0\ \text{ and }\  0\leq i\leq m,
\]
as required.
\end{proof}

\begin{corollary}\label{pre-m-Du-Bois-contracting}
Let $(R,\m)$ be a normal local ring essentially of finite type over
$\mathbb C$ such that $\Spec R\,\backslash\, V(\m)$ is regular. If $(R,\m)$ admits
a finite contracting local endomorphism
$\varphi\colon(R,\m)\to(R,\m)$, then $R$ is pre-$m$-Du Bois for every
$m\geq0$.
\end{corollary}

\begin{proof}
We may assume that $\dim R\geq2$.
We apply \Cref{thm:pre-k-Du-Bois-contracting} to
\[
    X=\Spec R,\qquad Z=V(\m).
\]
Since $\varphi$ is finite and local, $\varphi(\m)R$ is $\m$-primary; hence
$V(\m)$ is totally invariant. Since $\varphi$ is contracting, some iterate
satisfies
\[
    \varphi^{e_0}(\m)R\subseteq\m^2.
\]
Finally, $Z_{\red}=\Spec\kappa(\m)$ is regular and hence pre-$m$-Du Bois for
every $m\geq0$. Applying \Cref{thm:pre-k-Du-Bois-contracting} for each $m$, we obtain the
assertion.
\end{proof}

\section*{Use of AI}
The mathematical results and their original proofs were developed by the authors, and the initial manuscript was written without the use of AI. Subsequently, OpenAI's ChatGPT was used to check mathematical arguments, suggest revisions, and improve the proofs. It was also used to assist in drafting and revising the exposition, including the introduction and the presentation of the proofs. The authors independently verified all mathematical statements and proofs in the final manuscript and takes full responsibility for its content.

\section*{Acknowledgements}
We thank our colleagues for helpful conversations.
The first author was supported by JSPS KAKENHI Grant Numbers JP22KJ1771, JP24K16897, and the Inamori Foundation. The second author is supported by NSF CAREER grant 2540921 and NSF grant 2401360.
The third author was supported by JSPS KAKENHI Grant number JP24K16889. 

\bibliography{hoge}

\bigskip

\end{document}